\documentclass[12pt,a4paper]{article}

\usepackage[T1]{fontenc}
\usepackage{lmodern}
\usepackage[english]{babel}
\usepackage{microtype}
\usepackage{amsmath,amssymb,amsthm,mathtools}
\usepackage{enumitem}
\usepackage[nospace]{cite}
\usepackage[unicode,hidelinks]{hyperref}

\theoremstyle{plain}
\newtheorem{lemma}{Lemma}
\newtheorem{theorem}[lemma]{Theorem}
\newtheorem{proposition}[lemma]{Proposition}
\newtheorem{claim}[lemma]{Claim}
\theoremstyle{definition}
\newtheorem{definition}[lemma]{Definition}
\theoremstyle{remark}

\newcounter{proofstep}
\newcommand{\proofstep}[1]{\refstepcounter{proofstep}\label{#1}\textbf{Step \theproofstep.}}

\newcommand{\restr}[2]{\left.#1\right|_{#2}}
\newcommand{\R}{\mathbb{R}}
\newcommand{\N}{\mathbb{N}}
\newcommand{\Bfam}{\mathcal{B}}
\newcommand{\Cfam}{\mathcal{C}}
\newcommand{\Dfam}{\mathcal{D}}
\newcommand{\norm}[1]{\lVert#1\rVert}
\DeclarePairedDelimiter{\abs}{\lvert}{\rvert}
\DeclareMathOperator{\Int}{int}
\setlist[enumerate]{label=\arabic*),ref=\arabic*}

\title{Quasi-regular approximation of continuous maps into real projective spaces}
\author{Marcin Bilski \and Karolina Zając}
\date{}

\begin{document}

\maketitle

\begin{abstract}
\noindent We prove that continuous maps from compact subsets of $\mathbb{R}^m$ into real
projective spaces admit approximation in the compact-open topology by quasi-regular
maps of class $\mathcal{C}^l$, for any nonnegative integer $l$.
\end{abstract}



\section{Introduction}\label{sec:introduction}

In real algebraic geometry, various aspects of continuous rational functions have been studied for more than a decade
(see [\citen{banecki2024}--\citen{banecki2025},\citen{fernando2025,fernando-quarez-ueno2018,fichou-et-al2016,fichou-monnier-quarez2017,kollar-kucharz-kurdyka2018,kollar-nowak2015,kucharz2026,kucharz2024,kucharz-kurdyka2018-regulous,kucharz-kurdyka2018-bundles,monnier2018,zielinski2018}]).
It is well known that continuous rational maps are more flexible than regular ones
when it comes to approximation of continuous maps between real algebraic varieties.
For example, every continuous map $\mathbb{S}^1\times\mathbb{S}^1\to\mathbb{S}^2$
admits continuous rational approximation in the compact-open topology, whereas maps
which are not null homotopic cannot be approximated by regular ones
(cf.~\cite[Theorem~3.2]{bochnak-kucharz1987}, \cite[Example~1.10]{kucharz2024}, and
\cite[Corollary~4.13(ii)]{kucharz-kurdyka2018-regulous}).

However, continuous rational approximation in general does not exist for
continuous maps defined on a complicated subset of $\mathbb{R}^m$ even when
the range is so simple as $\mathbb{RP}^n$
(see \cite[Example~1.7 and Proposition~2.4]{kucharz2018}).
Our aim is to show that continuous maps from compact subsets of $\mathbb{R}^m$
into real projective spaces can be approximated in the compact-open topology by quasi-regular maps
defined below.

In this paper, all topological notions concerning subsets of $\mathbb{R}^m$ refer to
the Euclidean topology unless explicitly stated otherwise.
As a general reference to concepts of real algebraic geometry we give
\cite{bochnak-coste-roy1998} or \cite{mangolte2020}.

\begin{definition}\label{def:quasi-regular-zariski-open}
Let $X$ be a Zariski open subset of $\R^m$ and $l$ a nonnegative integer. A function
$g\colon X\to\R$ is said to be $\mathcal{C}^l$ \emph{quasi-regular} if it is
of class $\mathcal{C}^l$ and there exists a regular function
\[
  h\colon X\to\R
  \text{ such that }
  |g|=|h|.
\]
\end{definition}

\begin{definition}\label{def:quasi-regular-subset}
Let $S$ be any subset of $\R^m$ and $l$ a nonnegative integer. A function
$\widetilde g\colon S\to\R$ is said to be $\mathcal{C}^l$ \emph{quasi-regular}
if there exists a Zariski open neighborhood $X$ of $S$
in $\R^m$ and a $\mathcal{C}^l$ quasi-regular function $g\colon X\to\R$ such that
\[
  \restr{g}{S}=\widetilde g.
\]
\end{definition}

\begin{definition}\label{def:quasi-regular-map}
Let $S$ be any subset of $\R^m$ and $l$ a nonnegative integer. A map $g=(g_1,\ldots,g_r)\colon S\to\R^r$
is said to be $\mathcal{C}^l$ \emph{quasi-regular} if each component $g_i\colon S\to\R$ is
a $\mathcal{C}^l$ quasi-regular function.
\end{definition}

By a quasi-regular map we mean a $\mathcal{C}^0$ quasi-regular map.

Let $(x_1:\dots:x_{n+1})$ denote the homogeneous coordinates in the
real projective space $\R\mathbb{P}^{n}$
and $\alpha\colon\R\mathbb{P}^{n}\to\R^{(n+1)^2}$ be the
standard embedding given by
\[
  \alpha(x_1:\dots:x_{n+1})
    = \left(\frac{x_i x_j}{\displaystyle\sum_{k=1}^{n+1}x_k^2}\right)_{
        \substack{i=1,\ldots,n+1\\j=1,\ldots,n+1}}.
\]

Let $K$ be a compact subset of $\mathbb{R}^m$ and $l$ a nonnegative integer.
We say that a map $f\in\mathcal{C}(K,\alpha(\R\mathbb{P}^n))$ \textit{can be approximated by
$\mathcal{C}^l$ quasi-regular maps} if every neighborhood of $f$, with respect to the compact-open
topology, in $\mathcal{C}(K,\alpha(\R\mathbb{P}^n))$ contains a map
$g=(g_{i,j})\colon K\to\alpha(\R\mathbb{P}^n)\subset\R^{(n+1)^2}$,
where each $g_{i,j}\colon K\to\R$ is a $\mathcal{C}^l$ quasi-regular function.

Our \hyperref[thm:quasi-regular-projective-approximation]{main result} is the following.

\begin{theorem}\label{thm:quasi-regular-projective-approximation}
Let $K$ be a compact subset of $\mathbb{R}^m$ and $l$ a nonnegative integer. Then every continuous map from
$K$ to $\alpha(\R\mathbb{P}^n)$ can be approximated by $\mathcal{C}^l$ quasi-regular maps.
\end{theorem}

Let $\sigma_i\subset\R\mathbb{P}^{n}$ be given by
\[
  \sigma_i
    = \bigl\{(x_1:\dots:x_{n+1})\in\R\mathbb{P}^{n}:x_i=0\bigr\}.
\]
Let $\kappa_i\colon\R\mathbb{P}^{n}\setminus\sigma_i\to\R^n$ be the biregular
isomorphism defined by
\[
  \kappa_i(x_1:\dots:x_{n+1})
    = \left(\frac{x_j}{x_i}\right)_{1\le j\le n+1,\;j\ne i}.
\]

\noindent\phantomsection\label{rem:quasi-regular-affine-chart}\emph{Remark.}
Directly from the definitions of $\alpha$ and $\kappa_i$ it follows that if
$f=(f_{i,j})_{i,j}\colon K\to\alpha(\R\mathbb{P}^n)$ is a $\mathcal{C}^l$ quasi-regular map, then
$\kappa_i\circ\alpha^{-1}\circ f\colon K\setminus f^{-1}(\alpha(\sigma_i))\to\R^n$
is a $\mathcal{C}^l$ quasi-regular map.
Indeed,
\[
  \kappa_i\circ\alpha^{-1}\circ f
    = \left(\frac{f_{i,j}}{f_{i,i}}\right)_{j\ne i}
    = \left(\frac{f_{i,j}f_{i,i}}{f_{i,i}^{2}}\right)_{j\ne i}.
\]
Since $f_{i,i}$ does not vanish at any point of
$D_i=K\setminus f^{-1}(\alpha(\sigma_i))$, the function $1/f_{i,i}^{2}$ is regular
on $D_i$, and therefore the considered composition is $\mathcal{C}^l$ quasi-regular.

\medskip

The idea to approximate maps into real algebraic sets by
continuous ones whose coordinate functions agree in absolute value with continuous rational
functions first appeared in \cite{bilski2020}.
In \cite{bilski2020}, quasi-regulous maps are defined and used
to handle the approximation problem for continuous maps into Euclidean spheres.
Properties of quasi-regulous functions were subsequently studied in
\cite{kucharz-kurdyka2026}, where the quasi-regular functions on real algebraic varieties were introduced.

It is worth mentioning that quasi-regular maps (being contained in the class of
quasi-regulous ones) constitute a proper subclass of the class of piecewise-regular
maps introduced in \cite{kucharz2018} and later discussed in
\cite{bilski-kucharz2020} (cf.~\cite[Corollary~1]{bilski2020}).
Since real projective spaces are uniformly rational varieties, continuous maps from compact subsets of $\mathbb{R}^m$
with values in these spaces admit approximation by $C^l$ piecewise-regular ones, for any nonnegative integer $l$
(cf.~\cite[Theorem~1.1]{bilski-kucharz2020}). Thus, the main result of the present paper shows
that in the case of projective spaces approximation can be achieved by means of
objects from a more restrictive class.

\section{Proof of Theorem~\ref{thm:quasi-regular-projective-approximation}}\label{sec:proof-of-main-theorem}

Let $\norm{\cdot}$ be Euclidean norm in $\R^m$.
For a function $f\colon D\to\R$ set $\norm{f}_D:=\sup_D|f|$.

\begin{lemma}\label{lem:regular-approximation}
Let $\Omega$ be an open subset of $\R^m$. Let $G\subset\Omega$ be a
relatively compact open subset and $\Theta\subset\Omega$ a closed $\mathcal{C}^{\infty}$
submanifold of pure codimension $1$. Let $f\colon\Omega\to\R$ be a
continuous nonnegative function with $\overline{G}\cap f^{-1}(0)\neq\varnothing$. Then for every nonnegative integer $l,$ every $\varepsilon>0$
and every open neighborhood $E$ of $\overline{G}\cap f^{-1}(0)$ in $\Omega$ there
exist a finite family $\Bfam$ of closed Euclidean balls in $E$
and a nonnegative regular function $g\colon\R^m\to\R$ such that:
\begin{enumerate}
  \item\label{itm:zero-set-cover} $\overline{G}\cap f^{-1}(0)\subset\bigcup\Bfam$ and
        $\norm{f}_{\bigcup\Bfam}<\varepsilon$;
  \item\label{itm:two-components} for every $B\in\Bfam$, if $(\Int B)\cap\Theta\ne\varnothing$,
        then $(\Int B)\setminus\Theta$ has exactly two connected components
        and $\Int(B)\cap\Theta$ is the boundary of each of them in $\Int B$;
  \item\label{itm:boundary-zero-set} $\overline{G}\cap\bigcup\{\partial B:B\in\Bfam\}
        =\overline{G}\cap g^{-1}(0)$.
  \item\label{itm:uniform-approximation} $\norm{f-g}_{\overline{G}}<\varepsilon$.
  \item $g^{1/(l+1)}|_G$ is an analytic function.
\end{enumerate}
\end{lemma}

\begin{proof}
Fix a nonnegative integer $l$ and $\varepsilon>0$ and an open neighborhood $E$ of
$\overline{G}\cap f^{-1}(0)$ in $\Omega$.
There exists a family $\Cfam$ of open Euclidean balls in $E$ such that:
\[
  f^{-1}(0)\cap\overline{G}\subset\bigcup\Cfam
\]
and, for every $C\in\Cfam$, $\overline{C}\subset E$,
$\norm{f}_C<\varepsilon/3$ and if
$C\cap\Theta\ne\varnothing$, then $C\setminus\Theta$ has exactly two
connected components. Moreover, if $C\cap\Theta\neq\varnothing$, then
$C\cap\Theta$ is the boundary of each of the connected components of
$C\setminus\Theta$ in $C$. This follows by smoothness of $\Theta$ and
the fact that balls in $\Cfam$ can be chosen arbitrarily small.

Since $\overline{G}\cap f^{-1}(0)$ is compact, there exists a finite
subfamily $\Dfam$ of $\Cfam$ such that
\[
  \overline{G}\cap f^{-1}(0)\subset\bigcup\Dfam.
\]
Define
\[
  \Bfam:=\{\overline{D}:D\in\Dfam\}.
\]

There is $s\in\N$ such that $\Bfam=\{B_i\}_{i=1}^s$, where
\[
  B_i=\{x\in\R^m:\norm{x_i-x}^2-r_i^2\le 0\},
\]
for some $x_i\in\R^m$, and $r_i>0$.

Define
\[
  Q=\prod_{i=1}^s\bigl(\norm{x_i-x}^2-r_i^2\bigr)^{2(l+1)}.
\]

Applying the Stone--Weierstrass theorem to $\sqrt{f+\delta}$ on
$\overline{G}$ for $\delta>0$ small enough, we obtain a polynomial $R$
nonvanishing at any point of $\overline{G}$ such that $R^2$
approximates $f$ on $\overline{G}$ with any prescribed precision.

Let $U$ be an open neighborhood of $\bigcup\Bfam$ so small that
$\norm{f}_U<\varepsilon/2$. For $\eta>0$ small enough,
$\dfrac{Q}{Q+\eta}$ approximates $1$ on $\overline{G}\setminus U$
with any prescribed precision. Then
\[
  g:=R^2\cdot\frac{Q}{Q+\eta}
\]
satisfies
\[
  \overline{G}\cap\bigcup\{\partial B:B\in\Bfam\}
  =\overline{G}\cap Q^{-1}(0)=\overline{G}\cap g^{-1}(0).
\]
Furthermore,
\[
  \norm{f-g}_{\overline{G}\cap U}
    \le\norm{f}_{\overline{G}\cap U}+\norm{R^2}_{\overline{G}\cap U}
      <\varepsilon.
\]

Moreover,
\[
  \norm{f-g}_{\overline{G}\setminus U}<\varepsilon,
\]
as $\dfrac{Q}{Q+\eta}$ is arbitrarily close to $1$ and $R^2$ is
arbitrarily close to $f$ on $\overline{G}\setminus U$.

Finally, by the definition of $Q$ and the nonvanishing of $R$ at any point
of $G$, we have that $g^{1/(l+1)}|_G$ is an analytic function.
\end{proof}

Before we state and prove the main proposition of this section we need two more lemmas.

\begin{lemma}\label{lem:quasi-regular-compact}
Let $U\subset\R^m$ be open in the Euclidean topology and $l$ a nonnegative integer.
Let $K\subset U$ be compact,
and let $\widetilde g\colon U\to\R$ be a function of class $\mathcal{C}^l$.
Suppose that there exist a Zariski open neighborhood $X$ of $U$ in $\R^m$
and a regular function $h\colon X\to\R$ such that
$|\widetilde g|=\bigl|\restr{h}{U}\bigr|$.
Then $\restr{\widetilde g}{K}$ is a $\mathcal{C}^l$ quasi-regular function.
\end{lemma}

\begin{proof}[Proof of Lemma~\ref{lem:quasi-regular-compact}]
The function $\widetilde{g}$ is defined on a set $U$ open in the Euclidean topology. We need to construct a $\mathcal{C}^l$ quasi-regular function on a Zariski open neighborhood of $K$ which agrees with $\widetilde{g}$ on $K.$ 

To do this, take any open relatively compact subset $E$ of $U$ such that $K\subset E$.
Next cover the boundary of $E$ by a finite number of closed Euclidean balls
each of which is contained in $U$ and has empty intersection with $K$.
Let $V$ be the union of boundaries of these balls and let $W$ be the union
of all connected components of $U\setminus V$ which have a nonempty
intersection with $K$. Then $V$ is a real algebraic hypersurface hence
$X\setminus V$ is a Zariski open neighborhood of $K$.

Now the function $g\colon X\setminus V\to\R$ defined by
\begin{equation*}
  g(x)=
  \begin{cases}
    \widetilde g(x) & \text{for }x\in W\\
    h(x) & \text{for }x\in (X\setminus V)\setminus W
  \end{cases}
\end{equation*}
is of class $\mathcal{C}^l$ as $W$ and $(X\setminus V)\setminus W$ are disjoint
open (in the Euclidean topology) subsets of $X\setminus V$.

Moreover, $|g|=\bigl|\restr{h}{X\setminus V}\bigr|$, hence $g$ is $\mathcal{C}^l$ quasi-regular
and $\restr{g}{K}=\restr{\widetilde g}{K}$, so
$\restr{\widetilde g}{K}$ is $\mathcal{C}^l$ quasi-regular.
\end{proof}

The following definition and lemma are taken from \cite{bilski2020} (cf.~Lemma~3).

For an open set $U\subset\R^m$, let $\mathcal{C}^k_l(U)$ denote the collection of all functions
$v\colon U\to\R$ for which $|v|^{\frac{1}{l}}$ is of class $\mathcal{C}^k$.

\begin{lemma}\label{lem:regularity-of-sign-choices}
Let $U\subset\R^m$ be open, and let $k,l$ be integers satisfying
$k\ge 1$ and $l\ge k+1$. Suppose that $f\in\mathcal{C}^k_l(U)$.
If $g\colon U\to\R$ is continuous and $g(x)\in\{f(x),-f(x)\}$ for all $x\in U$,
then $g$ is of class $\mathcal{C}^k$.
\end{lemma}

For any map $f\colon\Omega\to\alpha(\R\mathbb{P}^{n})$ set
\[
  \Sigma_i(f)\coloneqq f^{-1}\bigl(\alpha(\sigma_i)\bigr).
\]

The \hyperref[prop:quasi-regular-projective-approximation]{following proposition} is the main ingredient of the proof of
Theorem~\ref{thm:quasi-regular-projective-approximation}.

\begin{proposition}\label{prop:quasi-regular-projective-approximation}
Let $\Omega\subset\R^m$ be an open subset, and $K\subset\Omega$ a compact set.
Let $f\colon\Omega\to\alpha(\R\mathbb{P}^{n})\subset\R^{(n+1)^2}$ be a continuous map
such that $\Sigma_i(f)$ is a $C^\infty$ submanifold of $\Omega$ of pure
codimension~$1$ for at least one $i\in\{1,\ldots,n+1\}$.
Then for every nonnegative integer $l$ there exists a $\mathcal{C}^l$ quasi-regular map $g\colon K\to\alpha(\R\mathbb{P}^{n})$
arbitrarily close to $\restr{f}{K}$ in the compact-open topology.
\end{proposition}

\noindent\textit{Proof.} \proofstep{step:lift}
We may assume that $\Sigma_1(f)$ is a $C^\infty$ submanifold of $\Omega$ of pure codimension~$1$.
From the definition of $\alpha$ it follows immediately that the homogeneous
coordinates $L_1,\ldots,L_{n+1}$ of
\[
  \alpha^{-1}\circ\restr{f}{\Omega\setminus\Sigma_1(f)}
  \colon \Omega\setminus\Sigma_1(f)\longrightarrow\R\mathbb{P}^{n}
\]
can be chosen to be continuous functions with $L_1(x)>0$ at every point $x$ of
$\Omega\setminus\Sigma_1(f)$. Replacing $L_i$ by
$L_i/\norm{(L_1,\ldots,L_{n+1})}$, we may assume that
$\norm{(L_1,\ldots,L_{n+1})}=1$, where $\norm{\cdot}$ denotes the
Euclidean norm on $\R^{n+1}$. In other words, for $L=(L_1,\ldots,L_{n+1})$
we have
\[
  L\colon\Omega\setminus\Sigma_1(f)\longrightarrow\mathbb{S}^{n}\subset\R^{n+1}.
\]

Now we extend $L$ to a (not necessarily continuous) function
$\Omega\to\mathbb{S}^{n}$, also denoted by $L$, as follows.
For $x\in\Sigma_1(f)$, if the limit
\[
  a=\lim_{\Omega\setminus\Sigma_1(f)\,\ni\,y\to x} L(y)
\]
exists, then we put $L(x)=a$. Otherwise we assign to $x$ either of the two
points of $\mathbb{S}^{n}$ whose coordinates are homogeneous coordinates of
$(\alpha^{-1}\circ f)(x)\in\R\mathbb{P}^{n}$.
Thus for every $x\in\Omega$, the coordinates of $L(x)$ in $\R^{n+1}$ are
homogeneous coordinates of $(\alpha^{-1}\circ f)(x)$ in $\R\mathbb{P}^{n}$.

Consequently, we have $\alpha\circ\pi\circ L=f$,
where, $\pi\colon\mathbb{S}^n\rightarrow\mathbb{RP}^n$ denotes the natural projection.
Since $L_i^2/\norm{L}^2$, $L_iL_j/\norm{L}^2$ are
components of the continuous map $f$, and $\norm{L}=1$, we get that
$\abs{L_i},\,L_iL_j\colon\Omega\to\R$ are continuous functions
(even though $L_i$ need not be continuous).

Let $\Theta$ be the set of all points of $\Omega$ at which $L$ is not continuous.\vspace*{2mm}

\noindent\phantomsection\label{rem:continuity-of-lift}\emph{Remark.}
For each $x\in\Sigma_1(f)$, if $\lim\limits_{\Omega\setminus\Sigma_1(f)\,\ni\,y\to x}L(y)$ exists,
then $L$ is continuous at~$x$.

\begin{proof}[Proof of the {\hyperref[rem:continuity-of-lift]{remark}}]
It is sufficient to check that each $L_i$ is continuous at the point $x$ as above.
If $L_i(x)=0$, there is nothing to prove, as $|L_i|$ is continuous.
If $L_i(x)<0$, then there is an open neighborhood $U$ of $x$ such that
$|L_i|>0$ on $U$ and $L_i<0$ on $U\setminus\Sigma_1(f)$.
Hence $L_i=-|L_i|$ on $U\setminus\Sigma_1(f)$.
It follows that each $L_j$ equals $\frac{L_iL_j}{-|L_i|}$ on
$U\setminus\Sigma_1(f)$, so $\restr{L_j}{U\setminus\Sigma_1(f)}$ extends
continuously to $U$.
Since $\Sigma_1(f)$ is nowhere dense in $\Omega$, by the definition of $L$
we have $L_i=-|L_i|$ throughout $U$.
Thus $L_i$ is continuous at $x$. The case $L_i(x)>0$ is very similar.
\end{proof}

Note that if $x\in\Theta$, and for some $i$, $L_i(x)\ne 0$, then the limit of
$\restr{L_i}{\Omega\setminus(\Sigma_1(f)\cup\Sigma_i(f))}$ at $x$ cannot exist. Otherwise this
limit would be nonzero (by construction of $L$) and the limit of
$\restr{L_j}{\Omega\setminus(\Sigma_1(f)\cup\Sigma_i(f))}
=\restr{\bigl(\frac{L_iL_j}{L_i}\bigr)}{\Omega\setminus(\Sigma_1(f)\cup\Sigma_i(f))}$
would exist for all $j$.
Then $L$ would be continuous at $x$ according to the \hyperref[rem:continuity-of-lift]{remark above}.

\begin{claim}\label{clm:discontinuities-of-lift}
The set $\Theta$ is the union of some of the connected components of $\Sigma_1(f)$.
\end{claim}

\begin{proof}[Proof of Claim~\ref{clm:discontinuities-of-lift}]
It is sufficient to show that $\Theta$ is both open and closed in $\Sigma_1(f)$.

In order to show that $\Theta$ is open in $\Sigma_1(f)$, assume on the contrary
that there exists a point $x\in\Theta$ for which every open neighborhood $U$ of
$x$ in $\Omega$ contains at least one point
$y_U\in\Sigma_1(f)\setminus\Theta$. Since
$\bigcap_{i=1}^{n+1}\Sigma_i(f)=\varnothing$, the point $x$ does not belong to
$\Sigma_i(f)$ for some $i\in\{2,\ldots,n+1\}$. Let $B$ be an open Euclidean
ball centered at $x$, so small that $B\cap\Sigma_i(f)=\varnothing$ and
$B\setminus\Sigma_1(f)$ has two connected components. Then
$B\setminus\Theta$ is connected, since any two points in this set can be
connected by a path passing through $y_B$.

Since $L_i(x)\ne0$, the function $L_i$ is not continuous at $x$, as otherwise
$L_j=\frac{L_iL_j}{L_i}$ would be continuous at $x$ for all $j$, contradicting
the discontinuity of $L$ at $x$. On the other hand, $\abs{L_i}$ is continuous,
so there exist $a,b\in B\setminus\Theta$ such that
$\operatorname{sgn}(L_i(a))=1$ and $\operatorname{sgn}(L_i(b))=-1$.
Let $\gamma\colon[0,1]\to B\setminus\Theta$ denote any path connecting $a$
and $b$. Then, by the continuity of $L_i$ on $\operatorname{Im}\gamma$, it
follows that $L_i(\gamma(t))=0$ for some $t\in(0,1)$, but this yields a
contradiction with $L_i^{-1}(0)\cap B=\Sigma_i(f)\cap B=\varnothing$.

To show that $\Theta$ is closed in $\Sigma_1(f)$, fix any point
$x\in\overline{\Theta}$, where the closure is taken in $\Sigma_1(f)$.
As before, there exists $i\in\{2,\ldots,n+1\}$ with $L_i(x)\ne0$.
If $L_i$ were continuous at $x$, it would have a constant sign in some
neighborhood $E$ of $x$. Then $\restr{L_i}{E}$ would be continuous, as
$\abs{L_i}$ is continuous. Consequently,
$\restr{L_j}{E}=\restr{\bigl(\frac{L_iL_j}{L_i}\bigr)}{E}$ would be
continuous for all $j$, implying the continuity of $\restr{L}{E}$. This
contradicts the fact that $E\cap\Theta\ne\varnothing$. Thus $L_i$ is not
continuous at $x$, showing that $x\in\Theta$.
\end{proof}

We assume that $\Theta$ is not empty as otherwise $L$ would be continuous.
In the case $\Theta=\varnothing$, the approximation of $f$ could be obtained directly by composing
polynomial approximation of $L$ with $\alpha\circ\pi$, where
$\pi\colon\mathbb{R}^{n+1}\setminus\{0\}\rightarrow\mathbb{RP}^n$ is the natural projection.
Thus $\Theta$ is a
smooth closed submanifold of $\Omega$ of pure codimension $1$.\vspace*{2mm}

\newpage
\noindent\proofstep{step:regular-approximation}
Fix $\varepsilon>0$ and a nonnegative integer $l$. Let $G$ be an open relatively compact subset of
$\Omega$ with $K\subset G$.
We have $\abs{L_i}^{-1}(0)=\Sigma_i(f)$.
Since
\[
  \bigcap_{i=1}^{n+1}\Sigma_i(f)=\varnothing,
\]
for $i=1,\ldots,n+1$ there exists an open neighborhood $E_i$ of
$\overline{G}\cap\Sigma_i(f)$ in $\Omega$ such that
\[
  \bigcap_{i=1}^{n+1}E_i=\varnothing.
\]

We may assume that $\overline{G}\cap\Sigma_i(f)$ is not empty for all $i$,
as otherwise the image of $\restr{(\alpha^{-1}\circ f)}{\overline{G}}$
would be contained in $\R\mathbb{P}^n\setminus\sigma_i$ for some $i$.
Since there exists a biregular isomorphism
$\kappa_i\colon\R\mathbb{P}^n\setminus\sigma_i\rightarrow\R^n$,
we would easily complete the proof of
Proposition~\ref{prop:quasi-regular-projective-approximation} by approximating
$\restr{(\kappa_i\circ\alpha^{-1}\circ f)}{K}$ with a polynomial map
and then composing with $\alpha\circ\kappa_i^{-1}$.

For each $i=1,\ldots,n+1$, apply Lemma~\ref{lem:regular-approximation} with $\Theta$ defined in Step~\ref{step:lift}
to obtain a finite family $\Bfam_i$ of closed Euclidean balls in $E_i$
and a nonnegative regular function $\widetilde{M}_i\colon\R^m\to\R$
such that
\begin{enumerate}
  \item\label{itm:step2-cover}
    $\overline{G}\cap\abs{L_i}^{-1}(0)\subset\bigcup\Bfam_i$
    and $\norm{\abs{L_i}}_{\bigcup\Bfam_i}<\varepsilon$.
  \item\label{itm:step2-components}
    For every $B\in\Bfam_i$, if $(\Int B)\cap\Theta\ne\varnothing$,
    then $(\Int B)\setminus\Theta$ has exactly two connected components
    and $\Int(B)\cap\Theta$ is the boundary of each of them in $\Int B$.
  \item\label{itm:step2-zero-set}
    $\overline{G}\cap\widetilde{M}_i^{-1}(0)
       =\overline{G}\cap\bigcup\{\partial B:B\in\Bfam_i\}$.
  \item\label{itm:step2-approximation}
    $\norm{\abs{L_i}-\widetilde{M}_i}_{\overline{G}}<\varepsilon$.
  \item\label{itm:step2-analytic-root}
    $\widetilde{M}_i^{1/(l+1)}|_G$ is an analytic function.
\end{enumerate}

\noindent\proofstep{step:products}
Given $\widetilde{M}_i$, we construct, for $i=1,\ldots,n+1$, a function
$M_i\colon G\setminus\Theta\rightarrow\R$, as follows.

First, we can write $\Bfam_i=\{B_{i,k}\}_{k=1}^{s_i}$, where each
$B_{i,k}$ is a closed Euclidean ball contained in $E_i$.
If $(\Int B_{i,k})\cap\Theta\ne\varnothing$, then
\[
  (\Int B_{i,k})\setminus\Theta=C_{i,k}^{-}\cup C_{i,k}^{+},
\]
where $C_{i,k}^{-}$ and $C_{i,k}^{+}$ are disjoint open connected subsets of
$\Int B_{i,k}$. If $(\Int B_{i,k})\cap\Theta=\varnothing$, then take
$C_{i,k}^{-}=\varnothing$ and $C_{i,k}^{+}=\mathrm{int}(B_{i,k})$.

Let $x\in G\setminus\Theta$. If $x\in G\setminus\bigcup\Bfam_i$, then define
\[
  M_i(x)\coloneqq\widetilde{M}_i(x)\,\operatorname{sgn}(L_i(x)).
\]
Otherwise, let $k_0$ be the smallest $k$ with $x\in B_{i,k}$.
If $x\in C_{i,k_0}^{-}$, then set $M_i(x)=-\widetilde{M}_i(x)$.
If $x\in C_{i,k_0}^{+}$, then set $M_i(x)=\widetilde{M}_i(x)$.
If $x\in\partial B_{i,k_0}$, then set $M_i(x)=0$.

\begin{claim}\label{clm:continuous-product-extension}
For $i,j=1,\ldots,n+1$, the function $M_iM_j\colon G\setminus\Theta\to\R$
extends to a continuous function $G\to\R$, also denoted by $M_iM_j$.
\end{claim}

\begin{proof}[Proof of Claim~\ref{clm:continuous-product-extension}]
Fix $i,j$. Let $x\in G\cap\Theta$.
If there is a $k$ such that either $x\in\partial B_{i,k}$ or
$x\in\partial B_{j,k}$, then set $(M_iM_j)(x)=0$.

Assume that $x$ does not belong to the boundary of any ball in $\Bfam_i$
or $\Bfam_j$. Then, by Step~\ref{step:lift}, property~\ref{itm:step2-components}) of Step~\ref{step:regular-approximation},
and the definition of $M_i$ and $M_j$, there is an open neighborhood $E$
of $x$ in $G$ such that $E\setminus\Theta$ has two connected components
$A,B$ with
\[
  \operatorname{sgn}(\restr{M_i}{A})=-\operatorname{sgn}(\restr{M_i}{B})
  \qquad\text{and}\qquad
  \operatorname{sgn}(\restr{M_j}{A})=-\operatorname{sgn}(\restr{M_j}{B}).
\]
Hence $M_iM_j$ has constant sign on $E\setminus\Theta$. Define
\[
  (M_iM_j)(x)\coloneqq
    \operatorname{sgn}\bigl(\restr{(M_iM_j)}{E\setminus\Theta}\bigr)
    \,\widetilde{M}_i(x)\widetilde{M}_j(x).
\]
Clearly, $M_iM_j$ is continuous at any point $x\in G\cap\Theta$ which
has an open neighborhood $E$ in $G$ as above.

If there is a $k$ such that $x\in\partial B_{i,k}$ or $x\in\partial B_{j,k}$,
then $\widetilde{M}_i(x)=0$ or $\widetilde{M}_j(x)=0$.
Hence $M_iM_j$ is continuous at $x$, since $\widetilde{M}_i$ and
$\widetilde{M}_j$ are continuous and
$\abs{M_iM_j}=\restr{(\widetilde{M}_i\widetilde{M}_j)}{G}$, no matter whether
$x$ belongs to $\Theta$ or not.

If $x\in G$ does not belong to
\[
  \Theta\cup\bigcup\{\partial B:B\in\Bfam_i\}
        \cup\bigcup\{\partial B:B\in\Bfam_j\},
\]
then $M_iM_j$ is continuous at $x$ by construction.
The continuous extension $G\rightarrow\mathbb{R}$ is unique since
$G\setminus\Theta$ is dense in $G$.
\end{proof}

\begin{claim}\label{clm:quasi-regular-coordinate}
For $i,j=1,\ldots,n+1$, the function
\[
  \frac{M_i M_j}{\displaystyle\sum_{k=1}^{n+1}M_k^2}
\]
is $\mathcal{C}^l$ quasi-regular on $K$.
\end{claim}

\begin{proof}[Proof of Claim~\ref{clm:quasi-regular-coordinate}]
By Claim~\ref{clm:continuous-product-extension}, the function $M_iM_j\colon G\rightarrow\mathbb{R}$ is continuous.
Since $|M_iM_j|=(\widetilde{M}_i\widetilde{M}_j)|_G$ and $(\widetilde{M}_i\widetilde{M}_j)^{1/(l+1)}$ is analytic on $G$,
we have that $M_iM_j$ is of class $\mathcal{C}^l$. This requires explanation only in the case $l\geq 1$ where Lemma~\ref{lem:regularity-of-sign-choices} implies the assertion.

Note that $\sum_{k=1}^{n+1}M_k^2>0$ because $M_k^2=\widetilde{M}_k^2$ on $G$ and
\[
  G\cap\widetilde{M}_k^{-1}(0)\subset E_k
  \qquad\text{and}\qquad
  \bigcap_{k=1}^{n+1}E_k=\varnothing.
\]
Moreover, we have
\[
  \left|\frac{M_iM_j}{\displaystyle\sum_{k=1}^{n+1}M_k^2}\right|
    = \frac{\widetilde{M}_i\widetilde{M}_j}
            {\displaystyle\sum_{k=1}^{n+1}\widetilde{M}_k^2}
  \qquad\text{on }G.
\]
Furthermore, $\frac{\widetilde{M}_i\widetilde{M}_j}{\sum_{k=1}^{n+1}\widetilde{M}_k^2}$
is regular on $X=\bigl\{\sum_{k=1}^{n+1}\widetilde{M}_k^2\ne0\bigr\}$,
which is a Zariski open subset of $\mathbb{R}^m$ containing $G$.
Therefore, we have that $\frac{M_iM_j}{\sum_{k=1}^{n+1}M_k^2}$
is $\mathcal{C}^l$ quasi-regular on $K$ by Lemma~\ref{lem:quasi-regular-compact}.
This proves the \hyperref[clm:quasi-regular-coordinate]{claim}.
\end{proof}

\noindent\proofstep{step:projective-map}
Let $g\colon G\to\alpha(\R\mathbb{P}^n)$ be the map whose components
$(g_{i,j})_{i,j=1,\ldots,n+1}$ are defined by
\[
  g_{i,j}(x)=\frac{(M_iM_j)(x)}{\displaystyle\sum_{k=1}^{n+1}M_k^2(x)}.
\]
The image of $G$ by $g$ is indeed contained in $\alpha(\R\mathbb{P}^n)$.
For points in $G\setminus\Theta$, this follows directly from the definition
of $M_i$ and $M_j$. For points in $G\cap\Theta$, it is sufficient to
observe that $g$ is continuous on $G$, that $G\setminus\Theta$ is dense in $G$,
and that $\alpha(\R\mathbb{P}^n)$ is a closed subset of $\R^{(n+1)^2}$.

In Step~\ref{step:products}, we have proved that the map $g$ is $\mathcal{C}^l$ quasi-regular on $K$.
To complete the proof of Proposition~\ref{prop:quasi-regular-projective-approximation},
it remains to check that $g_{i,j}$ is close to $L_iL_j$ on $K$
in the compact-open topology for all $i,j=1,\ldots,n+1$.

By \ref{itm:step2-approximation}) in Step~\ref{step:regular-approximation},
\begin{equation}\tag{\(\sharp\)}\label{eq:step4-product-moduli}
  \frac{\abs{M_iM_j}}{\displaystyle\sum_{k=1}^{n+1}M_k^2}
  \text{ is close to }
  \frac{\abs{L_iL_j}}{\displaystyle\sum_{k=1}^{n+1}L_k^2}
  =\abs{L_iL_j}
\end{equation}
on $K$.
Moreover, if $x\in K\cap\bigcup\Bfam_i$, then by \ref{itm:step2-cover}) and
\ref{itm:step2-approximation}) in Step~\ref{step:regular-approximation},
we have that both
\[
  \frac{(M_iM_j)(x)}{\displaystyle\sum_{k=1}^{n+1}M_k^2(x)}
  \qquad\text{and}\qquad (L_iL_j)(x)
\]
are close to $0$, so close to each other. Similarly for $x\in K\cap\bigcup\Bfam_j$.

If $x\in K\setminus\bigl((\bigcup\Bfam_i)\cup(\bigcup\Bfam_j)\bigr)$,
then by definition of $M_i$, $M_j$ and by Claim~\ref{clm:continuous-product-extension} we have
\[
  \operatorname{sgn}\bigl((M_iM_j)(x)\bigr)=\operatorname{sgn}\bigl((L_iL_j)(x)\bigr).
\]
Hence, by \eqref{eq:step4-product-moduli},
\[
  \frac{(M_iM_j)(x)}{\displaystyle\sum_{k=1}^{n+1}M_k^2(x)}
  \text{ is close to } (L_iL_j)(x).
\]
Thus $g_{i,j}$ approximates $L_iL_j$ on $K$ in the compact-open topology.
This completes the proof of Proposition~\ref{prop:quasi-regular-projective-approximation}.
\qed\vspace*{2mm}

The \hyperref[lem:smooth-projective-approximation]{following lemma} is rather well known. It is an immediate consequence of
\cite[Thm.~2.5, p.~78]{hirsch1976} and \cite[Thm.~3.3, p.~22]{hirsch1976}.

\begin{lemma}\label{lem:smooth-projective-approximation}
Let $\Omega$ be an open subset of $\R^m$ and $K\subset\Omega$ a compact subset.
Any $\mathcal{C}^{\infty}$ map $f\colon\Omega\to\alpha(\R\mathbb{P}^n)$
can be approximated on $K$ in compact-open topology by another
$\mathcal{C}^{\infty}$ map $g\colon\Omega\to\alpha(\R\mathbb{P}^n)$
such that $\Sigma_i(g)$ is either empty or a $\mathcal{C}^{\infty}$ hypersurface
for $i=1,\ldots,n+1$.
\end{lemma}

\noindent\textbf{Proof of Theorem~\ref{thm:quasi-regular-projective-approximation}.}
Now we are ready to complete the proof of Theorem~\ref{thm:quasi-regular-projective-approximation}.
Let $f\colon K\to\alpha(\R\mathbb{P}^n)$ be any continuous map.
By the Stone--Weierstrass theorem, $f$ can be approximated on $K$ by a polynomial map
$P\colon\R^m\to\R^{(n+1)^2}$. If this approximation is close enough, we can compose
$\restr{P}{\Omega}$, for some open neighborhood $\Omega$ of $K$, with the retraction onto $\alpha(\R\mathbb{P}^n)$ provided by the
tubular neighborhood theorem~\cite[Ch.~4, Thm.~5.1, p.~109]{hirsch1976}. Therefore we may assume that $f$ is a
$\mathcal{C}^{\infty}$ map defined on $\Omega$.

By Lemma~\ref{lem:smooth-projective-approximation} we may assume that each
$\Sigma_i(f)$ is either empty or a $\mathcal{C}^{\infty}$ hypersurface.
If any $\Sigma_i(f)$ is empty, then the image of $\alpha^{-1}\circ f$
is contained in $\R\mathbb{P}^n\setminus\sigma_i$.
Since there exists a biregular isomorphism
$\kappa_i\colon\R\mathbb{P}^n\setminus\sigma_i\to\R^n$, we can easily complete
the proof by approximating $\restr{(\kappa_i\circ\alpha^{-1}\circ f)}{K}$ with
a polynomial map and then composing with $\alpha\circ\kappa_i^{-1}$.
Thus we may assume that $\Sigma_i(f)$ is a $\mathcal{C}^{\infty}$ hypersurface
for some $i$. Now, application of Proposition~\ref{prop:quasi-regular-projective-approximation}
completes the proof of Theorem~\ref{thm:quasi-regular-projective-approximation}.\qed\vspace*{2mm}

\noindent\textbf{Acknowledgements} The first named author was partially supported by the National Science Center (Poland) under
Grant Number 2022/47/B/ST1/00211.

We used ChatGPT to check for accuracy, correct minor errors, locate references, convert portions of the hand written manuscript into LaTeX format, and improve the presentation of the results.

\renewcommand{\refname}{Bibliography}

{\raggedright
\noindent Marcin Bilski: Jagiellonian University, Faculty of Mathematics and
Computer Science, \L ojasiewicza~6, 30-348 Krak\'ow, Poland,\\
e-mail: \href{mailto:marcin.bilski@im.uj.edu.pl}{marcin.bilski@im.uj.edu.pl}\par
\medskip

\noindent Karolina Zając: Jagiellonian University, Faculty of Mathematics and
Computer Science, \L ojasiewicza~6, 30-348 Krak\'ow, Poland,\\
e-mail: \href{mailto:karolina.w.zajac@doctoral.uj.edu.pl}{karolina.w.zajac@doctoral.uj.edu.pl}\par}


\begin{thebibliography}{99}
\bibitem{banecki2024}
Banecki, J.: \href{https://arxiv.org/abs/2412.14412}{\emph{Extension of $k$-regulous functions from varieties of arbitrary dimension}},
arXiv:2412.14412, 2024.

\bibitem{banecki2025}
Banecki, J.: \href{https://doi.org/10.1007/s00208-024-02981-y}{\emph{Extensions of $k$-regulous functions from two-dimensional varieties}},
Math. Ann. 391, 2541--2585, 2025.

\bibitem{bilski2020}
Bilski, M.: \href{https://link.springer.com/article/10.1007/s00208-019-01835-2}{\emph{Approximation of maps into spheres by piecewise-regular maps of class $C^k$}},
Math. Ann. 378, 763--776, 2020.

\bibitem{bilski-kucharz2020}
Bilski, M., Kucharz, W.: \href{https://www.sciencedirect.com/science/article/pii/S0001870820303789}{\emph{Approximation by piecewise-regular maps}},
Adv. Math. 375, article 107350, 2020.

\bibitem{bochnak-coste-roy1998}
Bochnak, J., Coste, M., Roy, M.-F.: \href{https://doi.org/10.1007/978-3-662-03718-8}{\emph{Real Algebraic Geometry}},
Ergebnisse der Mathematik und ihrer Grenzgebiete, 3.~Folge, vol.~36, Springer-Verlag, Berlin, 1998.

\bibitem{bochnak-kucharz1987}
Bochnak, J., Kucharz, W.: \href{https://doi.org/10.1515/crll.1987.377.159}{\emph{Realization of homotopy classes by algebraic mappings}},
J. Reine Angew. Math. 377, 159--169, 1987.

\bibitem{fernando2025}
Fernando, J.~F.: \href{https://doi.org/10.1112/jlms.70241}{\emph{On the one-dimensional polynomial, regular, and regulous images of closed balls and spheres}},
J. Lond. Math. Soc. (2) 112(1), article e70241, 2025.

\bibitem{fernando-quarez-ueno2018}
Fernando, J.~F., Fichou, G., Quarez, R., Ueno, C.: \href{https://doi.org/10.1093/qmath/hay027}{\emph{On regulous and regular images of Euclidean spaces}},
Q. J. Math. 69(4), 1327--1351, 2018.

\bibitem{fichou-et-al2016}
Fichou, G., Huisman, J., Mangolte, F., Monnier, J.-P.: \href{https://doi.org/10.1515/crelle-2014-0034}{\emph{Fonctions régulues}},
J. Reine Angew. Math. 718, 103--151, 2016.

\bibitem{fichou-monnier-quarez2017}
Fichou, G., Monnier, J.-P., Quarez, R.: \href{https://doi.org/10.1007/s00209-016-1708-8}{\emph{Continuous functions on the plane regular after one blowing-up}},
Math. Z. 285, 287--323, 2017.

\bibitem{hirsch1976}
Hirsch, M.~W.: \href{https://doi.org/10.1007/978-1-4684-9449-5}{\emph{Differential Topology}},
Graduate Texts in Mathematics, vol.~33, Springer-Verlag, New York, 1976.

\bibitem{kollar-kucharz-kurdyka2018}
Kollár, J., Kucharz, W., Kurdyka, K.: \href{https://pure.mpg.de/rest/items/item_3117680/component/file_3117682/content}{\emph{Curve-rational functions}},
Math. Ann. 370, 39--69, 2018.

\bibitem{kollar-nowak2015}
Kollár, J., Nowak, K.: \href{https://doi.org/10.1007/s00209-014-1358-7}{\emph{Continuous rational functions on real and $p$-adic varieties}},
Math. Z. 279(1--2), 85--97, 2015.

\bibitem{kucharz2026}
Kucharz, W.: \href{https://doi.org/10.1016/j.matpur.2025.103841}{\emph{Algebraic approximation of submanifolds and approximation properties of regulous maps}},
J. Math. Pures Appl. (9) 207, article 103841, 2026.

\bibitem{kucharz2024}
Kucharz, W.: \href{https://www.cambridge.org/core/journals/compositio-mathematica/article/abs/approximation-and-homotopy-in-regulous-geometry/3025D27343051AE1362FAF61D7A2A1DD}{\emph{Approximation and homotopy in regulous geometry}},
Compos. Math. 160(1), 1--20, 2024.

\bibitem{kucharz2018}
Kucharz, W.: \href{https://link.springer.com/article/10.1007/s00208-017-1607-2}{\emph{Piecewise-regular maps}},
Math. Ann. 372, 1545--1574, 2018.

\bibitem{kucharz-kurdyka2018-regulous}
Kucharz, W., Kurdyka, K.: \href{https://www.mathunion.org/fileadmin/ICM/Proceedings/uploads/ICM-2018-vol2-ver1-eb.pdf#page=808}{\emph{From continuous rational to regulous functions}},
Proceedings of the International Congress of Mathematicians -- Rio de Janeiro 2018, vol.~II, World Scientific, 719--747, 2018.

\bibitem{kucharz-kurdyka2026}
Kucharz, W., Kurdyka, K.: \href{https://link.springer.com/article/10.1007/s10231-026-01715-y}{\emph{On quasi-regulous functions}},
Ann. Mat. Pura Appl. (4), published online 23 July 2026.

\bibitem{kucharz-kurdyka2018-bundles}
Kucharz, W., Kurdyka, K.: \href{https://doi.org/10.1515/crelle-2015-0105}{\emph{Stratified-algebraic vector bundles}},
J. Reine Angew. Math. 745, 105--154, 2018.

\bibitem{mangolte2020}
Mangolte, F.: \href{https://doi.org/10.1007/978-3-030-43104-4}{\emph{Real Algebraic Varieties}},
Springer Monographs in Mathematics, Springer, Cham, 2020.

\bibitem{monnier2018}
Monnier, J.-P.: \href{https://arxiv.org/abs/1603.04193}{\emph{Semi-algebraic geometry with rational continuous functions}},
Math. Ann. 372, 1041--1080, 2018.

\bibitem{zielinski2018}
Zieliński, M.: \href{https://link.springer.com/article/10.1007/s00013-017-1092-6}{\emph{Approximation of maps into spheres by regulous maps}},
Arch. Math. (Basel) 110, 29--34, 2018.
\end{thebibliography}
\end{document}